\documentclass{amsart}
\usepackage[T1]{fontenc}
\usepackage{epsfig}
\usepackage{amsmath}
\usepackage{amssymb}
\usepackage{amscd}
\usepackage{graphicx}
\usepackage{xcolor}
\usepackage{float}
\usepackage{verbatim}
\usepackage{bbm}
\usepackage{cancel}
\usepackage{enumerate}
\usepackage{hyperref}
\usepackage{bbm}
\usepackage[normalem]{ulem}
\usepackage{soul}
\newtheorem{thm}{Theorem}[section]
\newtheorem{lem}[thm]{Lemma}

\theoremstyle{remark}
\newtheorem{rem}[thm]{Remark}

\newtheorem{exam}[thm]{Example}

\def \N {\mathbb N}

\def \O {\mathcal O}
\def \Z {\mathbb Z}

\def \P {\mathcal P}

\def \eps {\varepsilon}
\def \bi {\mathsf{bi}}

\def \sq {sequence}

\def \tl {topological}
\def \im {invariant probability measure}
\def \inv {invariant}

\author[T.\ Downarowicz, D.\ Kwietniak, and G.\ Zhang]{Tomasz Downarowicz, Dominik Kwietniak and Guohua Zhang}
\address[downar@pwr.edu.pl]{Tomasz Downarowicz, Faculty of Pure and Applied Mathematics, Wroc\l aw University of Science and Technology, Wroc\l aw, Poland}

\address[dominik.kwietniak@uj.edu.pl]{Dominik Kwietniak, Faculty of Mathematics and Computer Science, Jagiellonian University, Krak\'ow, Poland}

\address[chiaths.zhang@gmail.com]{Guohua Zhang, School of Mathematical Sciences and Shanghai Center for Mathematical Sciences, Fudan University, Shanghai 200433, China}

\title{Induced G-action via multiorders}

\begin{document}

\begin{abstract}
Given a measure-preserving transformation of a probability space and a measurable subset $A$ of positive measure, the induced (first-return) transformation and the tower construction over a height function are classical, mutually inverse operations with entropies linked by Abramov's formula. We develop analogs of both operations for
measure-preserving actions of an arbitrary countably infinite amenable group $G$. The
direct attempt to induce a $G$-action on a subset $A$ of positive measure fails because the set of return times of a point carries no group structure in general. Similarly, a direct generalization of the tower construction is not possible. We overcome these difficulties by invoking the theory of multiorders developed in~Downarowicz et al.\ [Groups Geometry and Dynamics {\bf 18} (2024), pp. 25--65]. Using the fact that every free $G$-system is orbit-equivalent to a $\mathbb Z$-system through the successor map associated with a multiorder factor $(\tilde\O,\Theta,\nu,\rho)$, we induce on $A$ the $\mathbb Z$-action generated by the successor map and rebuild a $G$-action utilizing a special skew-product procedure over the same multiorder $(\tilde\O,\Theta,\nu,\rho)$. The resulting action, which we declare to be the desired induced $G$-action, is defined on the product space $(A\times\widetilde{\mathcal O}, \Sigma_A\otimes\Theta,\mu_A\times\nu)$ and obeys a generalization of Abramov's formula. 
For a multiorder of double entropy zero, the formula reduces to the unaltered Abramov's formula. In a similar fashion, we also introduce a tower construction over a $G$-action under a height function of finite integral, and we compute the entropy of the resulting tower $G$-system. Again, the formula generalizes that for $\Z$-actions and reduces to its unaltered form when a multiorder of double entropy zero is applied.
Finally, we prove that inducing and the tower construction for the $G$-action are, in a certain sense, inverse to each other (their composition allows one to retrieve the initial system).  
\end{abstract}

\thanks{The research of the third author is supported by the National Key Research and Development Program of China (No. 2021YFA1003204). The first two authors were supported by NCN (National Science Foundation, Poland), Grant no. 2022/47/B/ST1/02866. 
}

\maketitle

\tableofcontents

\section{Introduction: motivation and organization of the paper}
Poincar\'e Recurrence Theorem constitutes a foundational pillar of ergodic theory. It asserts that if $T\colon X\to X$ is a measure-preserving transformation of a probability space $(X,\Sigma,\mu)$ and $A\in\Sigma$ is a set of positive measure, then almost every element $x$ of $A$ returns to $A$, that is, for $\mu$-almost every $x\in A$ there exists a positive integer $n$ such that $T^nx\in A$. This permits the definition of the first return time of $x$ to $A$ by
\[R_A(x)=\min \{n\in \mathbb{N}:T^nx\in A\},\]
and of the induced map $T_A:A\to A$ specified by 
$$
T_A(x)=T^{R_A(x)}x.
$$
The induced map was introduced by Kakutani,~\cite[\S 3]{K}. Its key property is that it preserves the conditional measure $\mu_A$ of $\mu$ on $A$, leading to a new measure-preserving system $(A,\Sigma_A,\mu_A,T_A)$, where $\Sigma_A$ is the collection of measurable subsets of $A$. If $T$ is invertible and $A$ meets almost all orbits (i.e., $\mu\bigl(\bigcup_{n\in\Z}T^{-n}(A)\bigr)=1$) then Abramov's formula asserts that this system has entropy proportional to that of the original system, scaled by the inverse of $\mu(A)$. Therefore, passing to the induced transformation, we do not lose any of the system’s intrinsic complexity (the scaling factor arises solely from the normalization of the measure). This suggests that the original system can, in principle, be reconstructed from its induced version. Indeed, it can be recovered using the function $R_A$. The reconstruction is carried out by building a tower over $A$, in which $R_A$ acts as the height function. Conversely, if we begin by constructing a tower system over $(X,\Sigma,\mu,T)$ with a height function $H$ (in order for the measure on the tower to be finite and hence normalizable to a probability measure, we must assume that $H$  has a finite integral), then the original system reappears as the system induced on the base of the tower. Thus, inducing and tower construction may be viewed as mutually inverse operations.

Now consider a system generated not by a single transformation, but constituted by a countable infinite group of measure-preserving transformations. The Poincar\'e theorem still works (by essentially the same proof):  when we fix a set $A\in\Sigma$  of positive measure and observe the return ``times'' of a point $x\in A$ to $A$, we will almost surely see an infinite subset of the group. However, we immediately encounter difficulties when trying to define the induced action. It does not suffice to define a single ``first return time'' transformation; we would need to define an entire group of induced transformations, preferably isomorphic to the original acting group. Is this possible? The answer is, in most cases, negative because the structure of the set of return times typically fails to resemble a Cayley graph of any group. The miracle that makes this possible for $\Z$-actions is that any bi-infinite subset of $\Z$ is order-isomorphic to $\Z$ itself. This allows one to reinterpret the visits in $A$ of (almost) every point as the orbit of another $\Z$-action.  This phenomenon breaks down already for $\Z^2$, not to mention other (for example, non-commutative) countable groups.

Orbit equivalence provides an established method for transferring entropy results from \(\mathbb Z\)-actions to amenable group actions. For free ergodic actions, Rudolph and Weiss proved invariance of relative entropy under orbit changes measurable with respect to a common invariant factor \cite[Theorem~2.6]{RudolphWeiss}; their argument also uses an auxiliary direct product \cite[\S2]{RudolphWeiss}. Danilenko developed the formulation using
measured equivalence relations and cocycles \cite[\S\S3 and 5]{Danilenko}. Danilenko and Park used induced equivalence relations and restricted cocycles to obtain entropy, generator and Bernoulli results
\cite[Lemma~6.4 and \S\S6--7]{DanilenkoPark}. We use the multiorders of \cite{DOWZ} to construct induced and tower \(G\)-actions on product probability spaces. In particular, our induced action acts on \((A\times\widetilde{\mathcal O},\mu_A\times\nu)\) (the meaning of $\tilde\O$ will be explained later). 
We compute its entropy and describe its relation to the tower construction.

\medskip
The paper is organized as follows: Section~\ref{s2} is devoted to presenting our main tool---the multiorder---and to explaining its connection with orbit-equivalence to a $\Z$-action. This connection is achieved via the so‑called 
successor map, which serves as the transformation generating a $\Z$-action with the same orbits as the initial $G$-action.
In Section~\ref{failure}, we make a naive attempt to define the induced action directly on the set $A$ and demonstrate why this approach cannot succeed. Section~\ref{ss} introduces a skew product construction that turns any $\Z$-action into a $G$-action on the product space with the multiorder, and we show that this procedure is, in a certain sense, inverse to the passage to the $\Z$-action generated by the successor map.
This framework is then used in Section~\ref{success} to successfully define an induced action on $A\times\tilde\O$, where we also establish an analogue of Abramov’s formula. Finally, in Section~\ref{tower}, we introduce the tower construction under a height function with a finite integral and demonstrate that it both reverses and is reversed by the process of inducing.

\section{Background on multiorders}\label{s2}

Throughout, $G$ denotes a countably infinite discrete group with unity $e$. We call $G$
\emph{amenable} if it admits a \emph{(left) F\o lner sequence}, that is, a sequence
$(F_n)_{n\in\mathbb N}$ of nonempty finite subsets of $G$ with
\[
  \lim_{n\to\infty}\frac{|gF_n\,\triangle\,F_n|}{|F_n|}=0
  \qquad\text{for every }g\in G,
\]
where $\triangle$ denotes symmetric difference; for $G=\mathbb Z$, one may take
$F_n=\{0,1,\dots,n-1\}$. Every countable abelian group, and more generally every countable group of subexponential growth, is amenable.

From now on, $G$ is a fixed countably infinite amenable group,
and $\tau$ is a measure-preserving $G$-action on a standard probability space
$(X,\Sigma,\mu)$. The quadruple $(X,\Sigma,\mu,\tau)$ is called a \emph{$G$-system}. For
brevity, we write $gx$ rather than $\tau_g(x)$ for $x\in X$ and $g\in G$. The system is
\emph{free} if, for every $g\in G\setminus\{e\}$, the set $\{x\in X:gx=x\}$ has measure
zero.

We briefly recall some facts about entropy; for details, see
\cite{OrnsteinWeiss,KerrLi} and, for the relative theory, see \cite{WardZhang}. Let
$(X,\Sigma,\mu,\tau)$ be a $G$-system. For a finite measurable partition $\mathcal P$ of
$X$ we let
$$
H_\mu(\mathcal P)=-\sum_{P\in\mathcal P}\mu(P)\log\mu(P).
$$
Further, for a finite set $F\subseteq G$, we denote
$\mathcal P^{F}=\bigvee_{g\in F}\tau_g^{-1}\mathcal P$.
By the Ornstein--Weiss
theorem, for every F\o lner sequence $(F_n)_{n\in\mathbb N}$ the limit
\[
  h_\mu(\tau,\mathcal P)=\lim_{n\to\infty}\frac{1}{|F_n|}\,H_\mu\!\bigl(\mathcal P^{F_n}\bigr)
\]
exists and is independent of the choice of $(F_n)_{n\in\mathbb N}$; the \emph{measure-theoretic
(Kolmogorov--Sinai) entropy} of the system is
$h_\mu(\tau)=\sup_{\mathcal P}h_\mu(\tau,\mathcal P)$, the supremum taken over finite
partitions. For $G=\mathbb Z$ this is the classical entropy of the generating
transformation.

Given a $\tau$-invariant sub-$\sigma$-algebra $\mathcal F\subseteq\Sigma$ (equivalently, a
factor of the system), the \emph{relative measure-theoretic entropy} of a finite partition $\P$ is defined from the conditional entropy
\[
  H_\mu(\P\mid\mathcal F)
  =-\int_X\sum_{P\in\P}
     \mathbb E(\mathbf 1_P\mid\mathcal F)\,\log\mathbb E(\mathbf 1_P\mid\mathcal F)\,d\mu
\]
by
\[
  h_\mu(\tau\mid\mathcal F)
  =\sup_{\mathcal P}\,\lim_{n\to\infty}\frac{1}{|F_n|}\,
    H_\mu\!\bigl(\mathcal P^{F_n}\mid\mathcal F\bigr),
\]
where the supremum is taken over all
finite partitions. When $\mathcal F=\phi^{-1}(\Theta)$ is the sub-$\sigma$-algebra generated by a factor map
$\phi$ onto a system $(\widetilde{\mathcal O},\Theta,\nu,\rho)$, we abbreviate
$h_\mu(\tau\mid\rho):=h_\mu(\tau\mid\phi^{-1}(\Theta))$. The entropy addition formula for amenable group actions \cite{WardZhang} gives
\begin{equation}\label{split}
  h_\mu(\tau)=h_\mu(\tau\mid\rho)+h_\nu(\rho);
\end{equation}
in particular $h_\mu(\tau\mid\rho)=h_\mu(\tau)-h_\nu(\rho)$ whenever
$h_\nu(\rho)<\infty$, while $h_\mu(\tau\mid\rho)$ is defined, and the addition formula
remains valid, even when $h_\nu(\rho)=\infty$.


\subsection{The concept of a multiorder} This section is an excerpt from \cite{DOWZ} and contains the minimum information about multiorders necessary to comprehend the rest of this paper.
\smallskip

A linear order $\prec$ on $G$ is \emph{of type $\Z$} if every order interval $[a,b]^{\prec}=\{a,b\}\cup\{g\in G: a\prec g\prec b\}$ ($a,b\in G,\ a\prec b$) is finite and there are no minimal or maximal elements in $G$. In other words, $(G,\prec)$ is order-isomorphic to $(\Z,<)$. With each order $\prec$ of type $\Z$ on $G$ we can associate the unique bijection $\bi:\Z\to G$ which \emph{preserves the order} (i.e., satisfies, for all $k\in\Z$, $\bi(k)
\prec\bi(k+1)$) and is \emph{anchored} (i.e.\ satisfies $\bi(0)=e$). Conversely, every anchored bijection $\bi:\Z\to G$ defines an order $\prec$ on $G$ of type $\Z$ by $a\prec b\iff \bi^{-1}(a)<\bi^{-1}(b)$. From now on, we will switch freely between orders of type $\Z$ and anchored bijections, depending on what is more convenient in a given context.
We will also use $\bi(k)$ and $k^\prec$ interchangeably to denote the $|k|$th successor (resp.\ predecessor) of $e$ with respect to $\prec$ if $k$ is positive (resp.\ negative).
 
Let $\tilde\O$ denote the set of all orders of type $\Z$ of $G$ (equivalently, all anchored bijections from $\Z$ to $G$). This set is a subset of the family $G^\Z$ of all functions from $\Z\to G$. Thus, $\tilde\O$ inherits from $G^\Z$ a natural (metrizable and separable) \tl\ structure. The following lemma has already been stated without proof and used in \cite{DOWZ}. We decided that a proof deserves to be explicitly written in some place. 

\begin{lem}\label{gdelta}
The family $\tilde\O$ of all anchored bijections from $\Z$ to $G$ is of type $G_\delta$ in $G^\Z$.
\end{lem}

\begin{proof}
The set of anchored bijections can be written as $\tilde\O = I \cap S \cap A$, where $I$ stands for the set of injections, $S$ is the set of surjections, and $A=\{f\in G^\Z:f(0)=e\}$.
Since $A$ is obviously open (and closed), it is enough to show that $I$ and $S$ are both of type $G_\delta$.

For fixed $m,n\in\Z$ with $m\neq n$, the set
$$
A_{m,n}=\{f\in G^\Z: f(m)\neq f(n)\}
$$
is open since it is the following union of open sets
$$
A_{m,n}=\bigcup_{\substack{k,j\in G\\k\neq j}} \{f\in G^\Z: f(n)=k, f(m)=j\}.  
$$
Hence, the set $I$ of all injective functions is of type $G_\delta$ because
$$
I = \bigcap_{\substack{m,n \in \Z\\ m\neq n}} A_{m,n}.
$$

Similarly, for fixed $g\in G$, the set
$$
E_g=\{f\in G^\Z:\exists n\in\Z\ \text{s.t.}\ f(n)=g\} = \bigcup_{n\in\Z} \{f\in G^\Z: f(n)=g\}
$$
is open.
The set of surjections equals
$$
S = \bigcap_{g\in G}  E_g,
$$
and so it is also of type $G_\delta$.
\end{proof}
The sigma-algebra of Borel sets in $\tilde\O$ (viewed as a subset of $G^\Z$) will be denoted by $\Theta$. 

The group $G$ acts naturally on $\tilde\O$, as follows: for $\prec\ \in\tilde\O$ and $g\in G$ the image $\prec'\,=g(\prec)$ is given by 
\begin{equation*}
a\prec' b\iff ag\prec bg
\end{equation*}
(note that $\prec'$ is of type $\Z$).  
In terms of anchored bijections, this action follows the rule (see \cite[formula (2.2)]{DOWZ}):
\begin{equation}\label{bij}
(g(\mathsf{bi}))(n)= \mathsf{bi}(n+k)g^{-1}, \text{ where $k\in \mathbb{Z}$ is such that } g=\mathsf{bi}(k).
\end{equation}
It is elementary to see that the above action is Borel-measurable. The formula~\eqref{bij} is crucial for the majority of the calculations in this paper. The natural action of $G$ on $\tilde\O$ defined above will be denoted by $\rho$. It is known (see e.g.\ \cite[Theorem~2.6]{DOWZ}) that $\rho$ admits at least one (Borel) \im\ $\nu$ on~$\tilde\O$ (in fact, the existence of such a measure is equivalent to the amenability of the group $G$). For any such measure $\nu$, the measure-preserving $G$-system $(\tilde\O,\Theta,\nu,\rho)$ will be called a \emph{multiorder}. 
\begin{rem}\label{rem3} (\cite[Theorem~2.5]{DOWZ})
It is known that $\nu$-almost every $\prec\ \in\tilde\O$ is \emph{F\o lner}, that is, the order intervals $\{[e,n^\prec]: n\in \mathbb{N}\}$ form a F\o lner \sq\ in $G$.
\end{rem}
\begin{exam}
Although it is completely trivial, it will be useful to note that for $G=\Z$ the most natural multiorder is given by the Dirac measure $\nu$ concentrated on the singleton $\{<\}$ (the corresponding bijection is the identity on $\Z$). This singleton set is obviously invariant under the respective $\Z$-action and so is $\nu$.
\end{exam}

\subsection{\texorpdfstring{Multiorder factors of $G$-systems and orbit equivalence to $\Z$-systems}{Multiorder factors of G-systems and orbit equivalence to Z-systems}}

Recall that two measure-preserving actions (of possibly different groups $G$ and $\Gamma$), say $(X,
\Sigma,\mu,\tau)$ and $(Y,\Theta,\nu,\rho)$, are \emph{orbit equivalent} if there exists an isomorphism of measure spaces $\pi\colon (X,\Sigma,\mu)\to(Y,\Theta,\nu)$ which sends $\tau$-orbits to $\rho$-orbits. If $(Y,\Theta,\mu)=(X,\Sigma,\nu)$ and $\pi$ is the identity map, then 
we say that the systems are \emph{orbit equivalent via identity}. In this case, the actions $\tau$ and $\rho$ simply have the same orbits. Moreover, if two measurable actions $\tau$ on $(X,\Sigma)$ and $\rho$ on $(Y,\Theta)$ (again, of possibly different groups) have the same orbits, they preserve the same probability measures for which both actions are defined almost everywhere. 
\smallskip


The orbit-equivalence theorem for free amenable actions is due to Ornstein
and Weiss \cite{OrnsteinWeiss1980}. Connes, Feldman and Weiss proved the general
theorem for amenable measured equivalence relations
\cite[Theorem~10]{ConnesFeldmanWeiss}. The following multiorder representation
is \cite[Corollary~3.3]{DOWZ}; the associated successor map and equality of
orbits are given by \cite[Theorem~3.5]{DOWZ}.

\begin{thm} \label{cit1} Suppose $(X,\Sigma,\mu,\tau)$ is a free $G$-system. Then there exist a $\rho$-\inv\ Borel probability measure $\nu$ on $\tilde\O$ and a measure-theoretic factor map $\phi$ from $(X,\Sigma,\mu,\tau)$ to the multiorder $(\tilde\O,\Theta,\nu,\rho)$.
\end{thm}

A $G$-system $(X,\Sigma,\mu,\tau)$ equipped with a factor map $\phi$ to a multiorder $(\tilde\O,\Theta,\nu,\rho)$ will be denoted by $(X,\Sigma,\mu,\tau,\phi)$ and called a \emph{multiordered $G$-system}. With a multiordered $G$-system, one associates the \emph{successor map} $S:X\to X$ defined $\mu$-almost everywhere by the formula
\begin{equation}\label{suc1}
  S(x) = 1^{\prec_x}(x),  
\end{equation}
where $\prec_x\, = \phi(x)\in\tilde\O$ and $1^{\prec_x}(x)$ stands for $gx$, where $g=1^{\prec_x}$ (recall that, by convention, $gx$ refers to the action $\tau$). It can be proved (see \cite[Theorem 3.5, formula (3.3)]{DOWZ}) that for $\mu$-almost every $x\in X$ and every $k\in\Z$, we have 
\begin{equation}\label{suc2}
S^k(x)=\,k^{\prec_x}(x).
\end{equation}

Since $k^{\prec_x}=\bi_x(k)$, where $\bi_x:\Z\to G$ is a bijection corresponding to $\prec_x$, it follows that $\tau$ and $S$ have the same orbits. In particular, $S$ preserves~$\mu$, and the actions $(X,\Sigma,\mu,\tau)$ and $(X,\Sigma,\mu,S)$
are orbit equivalent via the identity.

\begin{rem}\label{rem4} (\cite[Remark~3.8]{DOWZ})
The converse is also true: if a $\Z$-system $(X,\Sigma,\mu,T)$ has the same orbits as a free $G$-system $(X,\Sigma,\mu,\tau)$, then there exists an \im\ $\nu$ on $\tilde\O$ and a factor map $\phi$ from $(X,\Sigma,\mu,\tau)$ to the multiorder $(\tilde\O,\Theta,\nu,\rho)$ such that the successor map $S$ associated with the multiordered $G$-system $(X,\Sigma,\mu,\tau,\phi)$ coincides with $T$.
\end{rem}

Note that every multiorder $(\tilde\O,\Theta,\nu,\rho)$ is itself a multiordered system (with the identity map in the role of $\phi$), and the associated successor map, henceforth denoted by $\tilde S$, satisfies, for each $k\in\Z$, the equality
\begin{equation}\label{suc3}
\tilde S^k(\prec)=k^\prec(\prec),
\end{equation}
where this time $k^\prec(\prec)$ refers to the action $\rho$.
\smallskip

If a $G$-system is not multiordered (or the natural multiorder factor is inconvenient for us; for instance, has positive entropy while we desire a zero entropy multiorder), we can always create a ``well multiordered'' $G$-system by taking the direct product $(X\times\tilde\O,\Sigma\otimes\Theta,\mu\times\nu,\tau\times\rho)$, where $(\tilde\O,\Theta,\nu,\rho)$ is a ``convenient'' multiorder. The role of $\phi$ is then played by the projection on the second coordinate.

\section{Induced action --- failed attempt}\label{failure}

This section is meant to demonstrate why the seemingly most natural attempt, trying to define the induced action directly on a set $A\subset X$ of positive measure, fails. The reader uninterested in tracking an unsuccessful attempt may skip to the next section. However, this section offers some valuable insight into the functioning of multiorders. 

So, suppose that we are given a multiordered $G$-system $(X,\Sigma,\mu,\tau,\phi)$ with the multiorder factor $(\tilde\O,\Theta,\nu,\rho)$ and let $A\in\Sigma$ be a set of positive measure $\mu$ on which we wish to define the induced action $\tau_A$ of $G$ in a way that generalizes the classical definition known for $\Z$-systems. The image of an element $x\in A$ by the transformation associated with $g\in G$ in the desired action $\tau_A$ will be denoted by $g_Ax$ (as this attempt is unsuccessful, the symbols $\tau_A$ and $g_A$ will later change their meaning). Note that $g_A$ denotes a transformation on $A$, but $g_A$ does not define a constant element of $G$; $g_A(x)$ equals $h_x(x)$, where $h_x$ depends on $x$.  

It seems natural to pass to the orbit-equivalent $\Z$-system $(X,\Sigma,\mu,S)$ generated by the successor map $S$ and use the transformation $S_A$ induced on $A$ in this $\Z$-system.
The task is now to turn the induced $\Z$-system $(A,\Sigma_A,\mu_A,S_A)$ into a $G$-system (here $\Sigma_A$ is the sigma-algebra of Borel subsets of $A$ and $\mu_A$ is the normalized restriction of $\mu$ to $\Sigma_A$). Given $x\in A$, let $\Z(x,A)=\{\dots,n_{-1},n_0,n_1,n_2,\dots\}$ denote the set of times of visits of the $S$-orbit of $x$ in $A$ with $n_0=0$ and the numbers $n_k$ ordered increasingly.
By the Poincar\'e theorem, for $\mu_A$-almost every $x$, this \sq\ is infinite in both positive and negative directions. Then the mapping $(x,k)\mapsto n_k$ is a bijection between $\Z$ and $\Z(x,A)$. Notice also that this mapping satisfies the \emph{cocycle equation}:
\begin{equation}\label{coc}
n_{k+l}=n_k+m_l,
\end{equation}
where $m_l$ is the $l$th return time to $A$ evaluated for $y=S^{n_k}x$. Indeed, if we are looking for the time of the $(k+l)$th visit of $x$ in $A$, we can first wait for the $k$th visit --- this takes $n_k$ steps, and at this moment, we are at $y$. Then we need to wait for the $l$th visit of $y$ in $A$, which adds another $m_l$ steps. 

Given $g\in G$, to define the image $g_Ax$, we find $k\in\Z$ such that $g=\bi_x(k)$. 
Since $n_k\in\Z(x,A)$, we know that $\bi_x(n_k)x=S^{n_k}x\in A$, so it is natural to put
\begin{equation}\label{fa}
g_Ax=\bi_x(n_k)x.
\end{equation}
In other words, the induced action is obtained via seemingly the most natural process of replacing $\bi_x(k)x$ with $\bi_x(n_k)x$. This process is a direct analog of how the induced transformation works for $\Z$-actions, in which case we have $T_A^k(x) = T^{n_k}(x)$. It is hard to imagine a more direct generalization. 

Unfortunately, this definition does not lead to a $G$-action, because the composition rule generally fails. To show this, we choose an element $h\in G$ and calculate the composed image $h_A(g_Ax)$. According to the above definition, we first need to establish the index $l$ such that $h=\bi_{g_Ax}(l)$. Since $\phi$ is a factor map, we have
$$
\prec_{g_Ax}=\phi(g_Ax)=g_A(\phi(x))=g_A(\prec_x), 
$$
and hence
\begin{equation}\label{h}
\bi_{g_Ax}=g_A(\bi_x) \text{ and }h=(g_A(\bi_x))(l).
\end{equation}

Next, according to our definition of the induced action, we need to find $m_l$, where
$\{\dots,m_{-1},m_0,m_1,m_2,\dots\}$ is the enumeration of $\Z(g_Ax,A)$ along $\bi_{g_Ax}$ and continue as follows:
\begin{multline*}
h_A(g_Ax) = \bi_{g_Ax}(m_l)g_Ax = (g_A(\bi_x))(m_l)g_Ax = \bi_x(n_k+m_l)(g_A)^{-1}g_Ax = \\
\bi_x(n_k+m_l)x,
\end{multline*}
with the third equality derived from~\eqref{bij} and \eqref{fa}. We have obtained a simple and appealing formula
$$
h_A(g_Ax)=\bi_x(n_k+m_l)x.
$$
This can be further simplified using the cocycle equality~\eqref{coc}, $n_k+m_l=n_{k+l}$ (note that $g_Ax=S^{n_k}x$), as a result of which we get 
$$
h_A(g_Ax)=\bi_x(n_{k+l})x.
$$

\smallskip
Now, we should calculate $(hg)_{\!A\,}x$. According to our tentative definition, we should first find $j$ such that $hg=\bi_x(j)$ and then let $(hg)_A(x) = \bi_x(n_j)x$. Thus, in order for the composition rule to hold in a free system, we should have $n_j=n_{k+l}$ or equivalently $j=k+l$, leading to $hg=\bi_x(k+l)$.
As a consequence, we would have 
$$
h=hgg^{-1}=\bi_x(k+l)g^{-1}=(g(\bi_x))(l),
$$
where in the last equality we have used \eqref{bij} again. On the other hand, we know that $h=(g_A(\bi_x))(l)$ by \eqref{h}; therefore, we would have $(g(\bi_x))(l)=(g_A(\bi_x))(l)$. This equality should hold for all $h\in G$ (i.e., for all $l\in\Z$) which would mean that the bijections $g(\bi_x)$ and $g_A(\bi_x)$ coincide. Moreover, this coincidence should hold for all $g$ and almost every $\bi_x\in\phi(A)$. To see that this is wrong, imagine that $(X,\Sigma,\mu,\tau)$ is itself a free multiorder $(\tilde\O,\Theta,\nu,\rho)$ (and $\phi$ is the identity). But the equality $g(\bi)=g_A(\bi)$ for all $g\in G$ and almost every $\bi\in A$ is possible only when $A$ is invariant under $\rho$. This drastically restricts the validity of our definition, rendering it practically useless.\footnote{This example does not affect $\Z$-actions for which the default multiorder is a singleton.}

\section{\texorpdfstring{Creating a $G$-action from a $\Z$-action}{Creating a G-action from a Z-action}}\label{ss}

\subsection{\texorpdfstring{The $\sigma$-construction}{The sigma-construction}}\label{Gc} The key step towards a successful definition of the induced $G$-action is learning how to turn any $\Z$-system $(X,\Sigma,\mu,T)$ into a $G$-system. To do this,
we will employ a multiorder $(\tilde\O,\Theta,\nu,\rho)$. We pass to the product space $X\times\tilde\O$ (equipped with the product sigma-algebra and the product measure $\mu\times\nu$), and for each $(x,\prec)\in X\times\tilde\O$ and any $g\in G$, we first find $k$ such that $g=\bi(k)$ (where $\bi$ is the bijection corresponding to $\prec$), and then we set
\begin{equation}\label{sigma}
g(x,\prec) = (T^kx,g(\prec)),
\end{equation}
where $g(\prec)$ refers to the action $\rho$. This is, in fact, a skew product action with $\rho$ in the base and the maps $T^k$ (with $k$ depending on $\prec$) on the fibers. Since the fiber maps $T^k$ preserve $\mu$, this skew product action preserves $\mu\times\nu$. We need to verify the composition rule (for skew products also known as the \emph{cocycle property}): for $h\in G$, we find $l$ such that $h=(g(\bi))(l)$, and we calculate
$$
h(g(x,\prec)) = h (T^k x, g (\prec)) = (T^l(T^kx), h(g(\prec)))=(T^{k+l}x,hg(\prec)),
$$
while, on the other hand, by \eqref{bij}, we have $h=\bi(k+l)g^{-1}$; hence, $hg=\bi(k+l)$, and $hg(x,\prec)$ evaluated according to~\eqref{sigma} also equals $(T^{k+l}x,hg(\prec))$, as needed. Let us denote the above action of $G$ on $(X\times\tilde\O,\Sigma\otimes\Theta,
\mu\times\nu)$ by $\sigma$. Since this construction will be used several times throughout this paper, we give it a concise name: the \emph{$\sigma$-construction}.

\subsection{\texorpdfstring{The $\sigma$-construction ``reverses'' the passage to the successor map and vice-versa}{The sigma-construction is ``inverse'' to passing to the successor map}}
Observe that the just constructed $G$-system $(X\times\tilde\O,\Sigma\otimes\Theta,\mu\times\nu,\sigma)$ is multiordered; the projection on the second coordinate factors it onto $(\tilde\O,\Theta,\nu,\rho)$. This gives rise to an orbit equivalent $\Z$-action generated by the successor map $S$, defined as follows
$$
S(x,\prec)=1^{\prec}(x,\prec)=(T^k(x),1^{\prec}(\prec)),
$$
where, according to~\eqref{suc2}, $1^{\prec}=\bi(k)$ (recall that now $\phi(x,\prec)=\,\prec$).

\begin{lem}\label{comp1}  In the setup as above, the $\Z$-action generated by $S$ is the direct product $(X,\Sigma,\mu,T)\times(\tilde\O,\Theta,\nu,\tilde S)$, where $\tilde S$ is given by \eqref{suc3}. 
\end{lem}
\begin{proof}
 Since $1^{\prec}=\bi(k)$ and, by convention, $1^{\prec}=\bi(1)$, we obtain $k=1$, regardless of $\prec$. We have shown that $S(x,\prec)=(Tx,\tilde S(\prec))$, i.e., the action of $S$ is the direct product of $T$ on $X$ and the successor map $\tilde S$ on $\tilde\O$.
\end{proof}

We have demonstrated that the application of the successor map ``reverses'' the $\sigma$-construction in the sense that it allows reconstructing the original system $(X,\Sigma,\mu,T)$; it suffices to ignore the second coordinate of the resulting $\Z$-system.
\smallskip

Also, the converse holds: if we begin with a multiordered $G$-system, pass to the orbit equivalent $\Z$-action generated by the successor map, and then apply the $\sigma$-construction, we will be able to retrieve the original $G$-system.

\begin{lem}\label{comp2}
Let $S$ be the successor map associated with a multiordered $G$-system $(X,\Sigma,\mu,\tau,\phi)$ with a multiorder factor $(\tilde\O,\Theta,\nu,\rho)$. Apply the $\sigma$-construction to the $\Z$-system $(X,\Sigma,\mu,S)$ using the same multiorder. Then the graph of $\phi$, $\Phi=\{(x,\phi(x)): x\in X\}\subset X\times\tilde\O$ is invariant under $\sigma$, and the restriction of $\sigma$ to $(\Phi,\Sigma_\Phi,\mu_\Phi)$ is isomorphic to $(X,\Sigma,\mu,\tau)$ via the projection onto the first coordinate (here $\Sigma_\Phi$ and $\mu_\Phi=(\mathsf{id},\phi)_*(\mu)$ correspond to $\Sigma$ and $\mu$ via this projection).
\end{lem}

\begin{proof}
According to~\eqref{sigma}, the $\sigma$-construction applied to the successor map $S$ yields an action $\sigma$ on the product space $X\times\tilde\O$. Now, with a pair $(x,\prec)\in X\times\tilde\O$, we associate two natural orders: $\prec$ and $\prec_x$. The action $\sigma$ is as follows:
$$
g(x,\prec)=(S^kx,g(\prec)),
$$
where $g=\bi(k)$ ($\bi$ corresponds to $\prec$). Now, $S^kx=\,k^{\prec_x}(x)$. For $(x,\prec)\in\Phi$, we have
$\prec\ =\,\prec_x$ and then $k^{\prec_x}=\bi(k)=g$, so 
$$
g(x,\prec)=(gx,g(\prec))=(gx,\phi(gx))
$$
(as $\phi$ is a factor map), which also belongs to $\Phi$. We find that $\Phi$ is $\sigma$-invariant. The fact that the projection on the first coordinate establishes an isomorphism between $(\Phi,\Sigma_\Phi,\mu_\Phi,\sigma|_\Phi)$ and $(X,\Sigma,\mu,\tau)$ is now obvious. 
\end{proof}

\subsection{Entropy of \texorpdfstring{$S$}{S} and of \texorpdfstring{$\sigma$}{sigma}}

The identities provided below in Theorems~\ref{entS} and~\ref{ent} combine \cite[Theorem~5.1]{DOWZ} with entropy addition
\cite{WardZhang}. The difference form of the first identity already appears in
\cite[Corollary~5.3]{DOWZ}, under the hypothesis \(h_\mu(S)<\infty\).
The relative entropy formulation applies without that finiteness assumption.

Consider a multiordered $G$-system $(X,\Sigma,\mu,\tau,\phi)$ with known entropy $h_\mu(\tau)$ and with a multiorder factor $(\tilde\O,\Theta,\nu,\rho)$ for which both entropies $h_\mu(\tau\mid\rho)$ and $h_\nu(\tilde S)$ are known (as always, $\tilde S$ is the successor map on $\tilde\O$). We want to derive the entropy $h_\mu(S)$ of the $\Z$-action $(X,\Sigma,\mu,S)$ where $S$ is the successor map on $X$. 
\begin{thm}\label{entS} Let $(X,\Sigma,\mu,\tau,\phi)$ be a multiordered $G$-system with a multiorder factor $(\tilde\O,\Theta,\nu,\rho)$.
The successor map satisfies
\[
  h_\mu(S) = h_\mu(\tau\mid\rho) + h_\nu(\widetilde S).
\]
\end{thm}

\begin{proof}
By \eqref{suc3} and the equivariance of $\phi$, the map $\phi$ intertwines
$S$ with $\widetilde S$, so $(\widetilde{\mathcal O},\Theta,\nu,\widetilde S)$ is a factor of $(X,\Sigma,\mu,S)$, hence~\eqref{split} applies:
\[
  h_\mu(S) = h_\mu(S\mid\widetilde S)+ h_\nu(\widetilde S).
\]
By \cite[Theorem~5.1]{DOWZ}, applied to the given multiordered system,
\(h_\mu(S\mid\widetilde S)=h_\mu(\tau\mid\rho)\).
Combining this identity with entropy addition proves the formula.
\end{proof}

\begin{rem}\label{notmu}
If a $G$-system $(X,\Sigma,\mu,\tau)$ is not multiordered (or its natural multiorder
factor is inconvenient), we first choose a convenient multiorder
$(\widetilde{\mathcal O},\Theta,\nu,\rho)$ and pass to the direct product system
$(X\times\widetilde{\mathcal O},\Sigma\otimes\Theta,\mu\times\nu,\tau\times\rho)$, which
is multiordered with the projection on the second coordinate as $\phi$. Its multiorder
factor is $(\widetilde{\mathcal O},\Theta,\nu,\rho)$, and since the conditional entropy of a product of two actions with respect to one of the components equals the entropy of the other component, we have 
$$
h_{\mu\times\nu}(\tau\times\rho\mid\rho)=h_\mu(\tau).
$$
Applying
Theorem~\ref{entS} to the product system $(X\times\widetilde{\mathcal O},\Sigma\otimes\Theta,\mu\times\nu,\tau\times\rho)$, we obtain  that the successor map $S$ on $X\times\widetilde{\mathcal O}$ has entropy
\[
  h_{\mu\times\nu}(S)
  = h_{\mu\times\nu}(\tau\times\rho\mid\rho) + h_\nu(\widetilde S)
  = h_\mu(\tau) + h_\nu(\widetilde S).
\]
\end{rem}
\smallskip

Next, let $(X,\Sigma,\mu,T)$ be a $\Z$-system whose entropy $h_\mu(T)$ is known. We want to find the entropy $h_{\mu\times\nu}(\sigma)$ of the $G$-system $(X\times\tilde\O,\Sigma\otimes\Theta,\mu\times\nu, \sigma)$ obtained via the $\sigma$-construction using a multiorder $(\tilde\O,\Theta,\nu,\rho)$ with known entropy~$h_\nu(\rho)$.
 
\begin{thm}\label{ent}  Let $(X,\Sigma,\mu,T)$ be a $\Z$-system and let
$(X\times\tilde\O,\Sigma\otimes\Theta,\mu\times\nu, \sigma)$ be the $G$-system obtained via the $\sigma$-construction using a multiorder $(\tilde\O,\Theta,\nu,\rho)$.
The following equality holds:
$$
h_{\mu\times\nu}(\sigma)=h_\mu(T)+h_{\nu}(\rho).
$$
\end{thm}
\begin{proof}Let $S$ be the successor map in the multiordered system $(X\times\tilde\O,\Sigma\otimes\Theta,\mu\times\nu,\sigma,\phi)$, where $\phi$ is the projection on the second coordinate. 
In particular, $(\widetilde{\mathcal O},\Theta,\nu,\rho)$ is a
factor of $(X\times\widetilde{\mathcal O},\Sigma\otimes\Theta,\mu\times\nu,\sigma)$; hence, by~\eqref{split},
\[
  h_{\mu\times\nu}(\sigma) = h_{\mu\times\nu}(\sigma\mid\rho)+h_\nu(\rho).
\]
By Lemma~\ref{comp1} the successor map of $\sigma$ equals $T\times\widetilde S$.
Since $\sigma$ and $S$ have the same orbits and the orbit equivalence via identity respects the multiorder factor, it is also an orbit equivalence between the actions of $\rho$ and that of $\widetilde S$ on $(\tilde\O,\Theta,\nu)$. Now, the Rudolph--Weiss theorem (\cite[Theorem~5.1]{DOWZ}) gives
\[
  h_{\mu\times\nu}(\sigma\mid\rho)
  = h_{\mu\times\nu}(T\times\widetilde S\mid\widetilde S) = h_\mu(T).
\]
The proof is concluded by combining the above equalities. 
\end{proof}

\section{Induced \texorpdfstring{$G$}{G}-action -- successful attempt}\label{success}
\subsection{The definition}\label{defind}
Let $(X,\Sigma,\mu,\tau,\phi)$ be a multiordered $G$-system with a multiorder factor $(\tilde\O,\Theta,\nu,\rho)$ and let $S$ denote the respective successor map. For a measurable subset $A\subset X$ of positive measure $\mu$, we let $S_A$ denote the first return-time map to $A$ in the $\Z$-system $(X,\Sigma,\mu,S)$.
We can now define the \emph{$G$-action induced by $\tau$ on $A$} simply by applying  the $\sigma$-construction to $(A,\Sigma_A,\mu_A,S_A)$, using the same multiorder $(\tilde\O,\Theta,\nu,\rho)$, and declare the resulting action on $(A\times\tilde\O,\Sigma_A\otimes\Theta,\mu_A\times\nu)$ to be the desired induced $G$-action~$\tau_A$. 
\smallskip

Danilenko and Park \cite[Lemma~6.4]{DanilenkoPark} consider a cocycle \(\alpha\)
over an ergodic hyperfinite measure-preserving equivalence relation
\(\mathcal R\), and restrict it to \(\mathcal R\cap(A\times A)\), with
normalized measure on \(A\). They prove entropy scaling and a correspondence
between generators. Their Bernoulli assertion additionally assumes that
\(\mathcal R\) is generated by a Bernoulli \(G\)-action and that \(A\) is an
atom of a finite independent generating partition.
Here we construct a \(G\)-action on
\((A\times\widetilde{\mathcal O},\mu_A\times\nu)\) by applying the
\(\sigma\)-construction to \(S_A\); its successor is
\(S_A\times\widetilde S\).

For a better understanding of the induced $G$-action, let us analyze how $\tau_A$ actually works.  Choose $(x,\prec)\in A\times\tilde\O$ and let $\bi$ be the bijection corresponding to $\prec$. Choose any $g\in G$ and let $k$ be such that $\bi(k)=g$. Then, according to~\eqref{sigma}, we have
\begin{equation}\label{sa}
g_A(x,\prec) = (S_A^k(x),g(\prec)).
\end{equation}

\begin{rem}\label{diff}
We have $S_A^k(x)=S^{n_k}(x)$, where $(n_k)_{k\in\Z}$ is the enumeration of $\Z(x,A)$ along the bijection $\bi_x$ corresponding to $\prec_x =\phi(x)$, as in Section~\ref{failure}. The essential difference between \eqref{sa} and \eqref{fa} (in the ``unsuccessfull attempt'') is that now the choice of $k$ depends on $\prec$ (not on $\prec_x$) and is independent of $x$.
\end{rem}

\begin{rem}\label{genz}
Although the definition requires a passage to the product space, still, it generalizes the standard definition of inducing for $\Z$-actions because on $\Z$, by default, we choose the multiorder to be a singleton. Then every $\Z$-system is multiordered and the product space $A\times\tilde\O$ can be identified with $A$.
\end{rem}

\begin{rem}\label{prod}
If a $G$-system $(X,\Sigma,\mu,\tau)$ is not multiordered, then we replace it by the direct product system $(X\times\tilde\O,\Sigma\otimes\Theta,\mu\times\nu,\tau\times\rho)$ with a convenient multiorder 
$(\tilde\O,\Theta,\nu,\rho)$. In addition, we should replace $A$ by $A\times\tilde\O$. In this case, the induced action $\tau_A$ will be defined on the triple product 
$(A\times\tilde\O\times\tilde\O,\Sigma_A\otimes\Theta\otimes\Theta,\mu_A\times\nu\times\nu)$ by
$$
g_A(x,\prec_1,\prec_2) = (\bi_{\prec_1}(n_k)x,\tilde S^{n_k}(\prec_1),g(\prec_2)),
$$
where $k$ satisfies $g=k^{\prec_2}$ and the \sq\ $(n_i)_{i\in\Z}$ is determined by both $x$ and~$\prec_1$.
\end{rem}

\subsection{Abramov's formula}

For an invertible measure-preserving transformation \(T\) and a measurable set
\(A\) of positive measure meeting almost every orbit, Abramov's formula
\cite{Abramov}, applied on ergodic components if necessary, gives
$$
h_{\mu_A}(T_A)=\frac{h_\mu(T)}{\mu(A)}.
$$

Combining this classical formula with the two entropy identities of the
preceding section we obtain the following result.

\begin{thm}\label{abr}
Let $(X,\Sigma,\mu,\tau,\phi)$ be a multiordered $G$-system, and $A\in\Sigma$ be a set of positive measure which meets almost all orbits (i.e., $\mu\bigl(\bigcup_{g\in G}g(A)\bigr)=1$). For the induced $G$-system $(A\times\widetilde{\mathcal O},\Sigma_A\otimes\Theta, \mu_A\times\nu,\tau_A)$, we have
\[
  h_{\mu_A\times\nu}(\tau_A)
  = \frac{h_\mu(\tau\mid\rho)+h_\nu(\widetilde S)}{\mu(A)} + h_\nu(\rho).
\]
\end{thm}

\begin{proof}
The induced $G$-system is obtained by applying the $\sigma$-construction to the induced $\mathbb Z$-system $(A,\Sigma_A,\mu_A,S_A)$, so Theorem~\ref{ent} yields
$$
h_{\mu_A\times\nu}(\tau_A)=h_{\mu_A}(S_A)+h_\nu(\rho).
$$
By Abramov's formula for $\mathbb Z$-actions~\cite{Abramov}, whenever $A$ meets almost all orbits, we have 
$$
h_{\mu_A}(S_A)=\frac{h_\mu(S)}{\mu(A)},
$$
where 
$$
h_\mu(S)=h_\mu(\tau\mid\rho)+h_\nu(\widetilde S),
$$
by Theorem~\ref{entS}. The proof is finished by combining the above equalities.
\end{proof}

\begin{rem}\label{rem5}
If a $G$-system $(X,\Sigma,\mu,\tau)$ is not multiordered and we replace it by the direct product system $(X\times\tilde\O,\Sigma\otimes\Theta,\mu\times\nu,\tau\times\rho)$, then by applying Remark \ref{notmu} the formula slightly simplifies:
$$
h_{\mu_A\times\nu\times\nu}(\tau_A)=\frac{h_\mu(\tau)+h_\nu(\tilde S)}{\mu(A)}+h_{\nu}(\rho).
$$
\end{rem}

\begin{rem}\label{rem1}
There exists a multiorder $(\tilde\O,\Theta,\nu,\rho)$ with \emph{double entropy zero}, that is, such that
$h_{\nu}(\rho)=h_{\nu}(\tilde S)=0$ (see \cite[Corollary~3.9]{DOWZ}). It makes sense to choose such a multiorder as the ``convenient'' one, because then, in the situation described above, the undisturbed Abramov's formula holds: $h_{\mu_A\times\nu\times\nu}(\tau_A)=\frac{h_\mu(\tau)}{\mu(A)}$.
\end{rem}

\section{Tower construction}\label{tower}
We shall now describe a construction analogous to that of a tower system over a $\Z$-system $(X,\Sigma,\mu,T)$ under a measurable height function $H:X\to\N$ with finite integral. Recall that the tower system $(X^H,\Sigma^H,\mu^H,T^H)$ is defined on the set
$$
X^H=\{(x,n)\in X\times\N: 1\le n\le H(x)\},
$$
where $\Sigma^H$ is the restriction of the product sigma-algebra $\Sigma\times 2^\N$ to $X^H$. Similarly, the measure $\mu^H$ is the normalized restriction of the infinite measure $\mu\times\theta$ to measurable subsets of $X^H$, where $\theta$ is the counting measure on $\N$. Since $H$ has a finite integral, this restriction is finite and thus can be normalized.
Finally, the transformation $T^H$ is given for $(x,n)\in X^H$ by
$$
T^H(x,n)=
\begin{cases}
(x,n+1)& \text{if }1\le n<H(x),\\
(Tx,1)& \text{if }n=H(x).
\end{cases}
$$
The tower construction is, in some sense, inverse to that of inducing: if, in the tower system $(X^H,\Sigma^H,\mu^H,T^H)$, we take $A=X\times\{1\}$, then 
\begin{equation}\label{sts}
\text {the induced system $(A,(\Sigma^H)_A,(\mu^H)_A,(T^H)_A)$ is isomorphic to $(X,\Sigma,\mu,T)$}. 
\end{equation}
Note that in the tower system, the base $X\times\{1\}$ meets every orbit. Thus, Abramov's formula \cite{Abramov} applies. Since the induced transformation is isomorphic to \(T\), we obtain
$h_{\mu^H}(T^H)=\mu^H(X\times\{1\})h_\mu(T)$. Clearly, $\mu^H(X\times\{1\})=\frac1{\int H\,d\mu}$, so
\begin{equation}\label{towent}
h_{\mu^H}(T^H)=\frac{h_\mu(T)}{\int H\,d\mu}.
\end{equation}

Conversely, suppose in $(X,\Sigma,T,\mu)$ we choose a set $A$ of positive measure which meets almost all orbits, and let $H$ be the function of the first return time to $A$. That is, we let $H(x)=\min\{k\ge1: T^kx\in A\}$ (for $x\in A$). Then, by Kac's Lemma (see \cite[Theorem 3]{Saussol} for the not necessarily ergodic case), $H$ has a finite integral with respect to $\mu_A$ (equal to $\frac1{\mu(A)}$), and 
\begin{equation}\label{tst}
\text {the tower system $(A^H,(\Sigma_A)^H,(\mu_A)^H,(T_A)^H)$ is isomorphic to $(X,\Sigma,\mu,T)$}. 
\end{equation}

\subsection{The construction}\label{deftow}
We aim for a tower construction for amenable group actions that would generalize that for $\Z$-actions, and be, in some sense, inverse to the process of inducing defined in the preceding section. 

And so, let $(X,\Sigma,\mu,\tau,\phi)$ be a multiordered $G$-system with a multiorder factor $(\tilde\O,\Theta,\nu,\rho)$, and let $H\colon X\to\N$ be a measurable function with a finite integral. Let $(X,\Sigma,\mu,S)$ denote the $\Z$-system generated by the corresponding successor map. We can now apply the tower construction for $\Z$-actions to create the tower system $(X^H,\Sigma^H,\mu^H,S^H)$. Let $\tau^H$ be the $G$-action on $(X^H\times\tilde\O,\Sigma^H\otimes\Theta,\mu^H\times\nu)$ obtained by applying the
$\sigma$-construction to $(X^H,\Sigma^H,\mu^H,S^H)$ using the same multiorder $(\tilde\O,\Theta,\nu,\rho)$ as before. The $G$-system $(X^H\times\tilde\O,\Sigma^H\otimes\Theta,\mu^H\times\nu,\tau^H)$ is declared to be the \emph{tower $G$-system over $(X,\Sigma,\mu,\tau)$ under the height function $H$}.

As in Remark~\ref{genz}, the above construction, although requiring the passage to a product space, is a direct generalization of the tower construction for $\Z$-actions, as long as we use the singleton multiorder on $\Z$.

\subsection{Entropy of the tower \texorpdfstring{$G$}{G}-system}
The following identity combines the classical tower entropy formula with the
entropy identities proved above.


\begin{thm}\label{enttow}
The tower $G$-system $(X^H\times\widetilde{\mathcal O},\Sigma^H\otimes\Theta,
\mu^H\times\nu,\tau^H)$ has entropy
\[
  h_{\mu^H\times\nu}(\tau^H)
  = \frac{h_\mu(\tau\mid\rho)+h_\nu(\widetilde S)}{\int H\,d\mu} + h_\nu(\rho).
\]
\end{thm}

\begin{proof}
By Theorem~\ref{entS} the successor map has entropy
$h_\mu(S)=h_\mu(\tau\mid\rho)+h_\nu(\widetilde S)$. By \eqref{towent}, the
$\mathbb Z$-tower system built over the $\Z$-action generated by the successor map has entropy
$$
h_{\mu^H}(S^H)=\frac{h_\mu(S)}{\int H\,d\mu} = \frac{h_\mu(\tau\mid\rho)+h_\nu(\widetilde S)}{\int H\,d\mu}.
$$ 
Finally, the application of the $\sigma$-construction results in the addition of $h_\nu(\rho)$ (see Theorem~\ref{ent}), which concludes the proof.
\end{proof}

\begin{rem}\label{nmut}
If we start from a $G$-system $(X,\Sigma,\mu,\tau)$ which is not multiordered, we first need to create the direct product system $(X\times \tilde\O,\Sigma\otimes\Theta,\mu\times\nu,\tau\times\rho)$ with a convenient multiorder $(\tilde\O,\Theta,\nu,\rho)$ and extend the function $H$ to $X\times\tilde\O$ by the rule $H(x,\prec)=H(x)$. Clearly, the extended function has a finite integral with respect to $\mu\times\nu$.
The above construction then leads to a tower system of the form 
$((X\times\tilde\O)^H\times\tilde\O,(\Sigma\otimes\Theta)^H\otimes\Theta,(\mu\times\nu)^H\times\nu,\tau^H)$. However, since $H$ depends only on the first coordinate, we have $(X\times\tilde\O)^H=X^H\times\tilde\O,\ (\Sigma\otimes\Theta)^H=\Sigma^H\otimes\Theta$ and $(\mu\times\nu)^H=\mu^H\times\nu$, so the tower system is $(X^H\times\tilde\O\times\tilde\O,\Sigma^H\otimes
\,\Theta\,\otimes\,\Theta,\mu^H\times\nu\times\nu,\tau^H)$.
In this case, by applying Remark \ref{notmu} the entropy formula in Theorem~\ref{enttow} simplifies a bit: 
$$
h_{\mu^H\times\nu\times\nu}(\tau^H)=\frac{h_\mu(\tau)+h_\nu(\tilde S)}{\int H\,d\mu}+h_\nu(\rho).
$$
\end{rem}

\begin{rem}\label{d0}
If, in the situation described above, we choose a multiorder with double entropy zero, we will obtain a direct analog of formula~\eqref{towent}:
$$
h_{\mu^H\times\nu\times\nu}(\tau^H)=\frac{h_\mu(\tau)}{\int H\,d\mu}.
$$
\end{rem}

\subsection{The tower construction and inducing are mutual inverses}
We will now verify that by composing the tower construction with inducing (in either order), we can retrieve the original system (as a subsystem of a factor of a larger system).

\begin{thm}\label{towind}
Let $(X,\Sigma,\mu,\tau,\phi)$ be a multiordered $G$-system with a multiorder factor $(\tilde\O,\Theta,\nu,\rho)$. Let $H:X\to\N$ be a finite integral height function, and let
$(X^H\times\tilde\O,\Sigma^H\otimes\Theta,\mu^H\!\times\nu,\tau^H)$ be the corresponding tower $G$-system as defined in subsection~\ref{deftow}. Let $A=X\times\{1\}\times\tilde\O\subset X^H\times\tilde\O$. 
Then, the $G$-system induced on $A$ within this tower system according to the procedure described in subsection~\ref{defind} has the form $(X\times\tilde\O\times\tilde\O,\Sigma\otimes\Theta\otimes\Theta,\mu\times\nu\times\nu,(\tau^H)_A)$ 
such that the projection on the first and third coordinates is a factor map. Let $(X\times\tilde\O,\Sigma\otimes\Theta,\mu\times\nu,\sigma)$ denote the respective factor $G$-system.
Let $\Phi$ denote the graph of $\phi$ in this factor system. Then $\Phi$ is $\sigma$-invariant and the restriction of $\sigma$ to $(\Phi,\Sigma_\Phi,\mu_\Phi)$ is isomorphic to the original $G$-system $(X,\Sigma,\mu,\tau)$.
\end{thm}

\begin{proof}
The formulation of the lemma refers to a $G$-system whose construction involves six steps altogether: 
\begin{enumerate}
    \item Passing from the multiordered $G$-system $(X,\Sigma,\mu,\tau,\phi)$ to the $\Z$-system $(X,\Sigma,\mu,S)$ with the action of the successor map $S$;
    \item building the tower $\Z$-system $(X^H,\Sigma^H,\mu^H,S^H)$;  
    \item building the $G$-system
    $(X^H\times\tilde\O,\Sigma^H\otimes\Theta,\mu^H\!\times\nu,\tau^H)$ by applying the $\sigma$-construction to the preceding $\Z$-system;
    \item passing to the $\Z$-system $(X^H\times\tilde\O,\Sigma^H\otimes\Theta,\mu^H\!\times\nu,S^{\tau^H})$, where 
    $S^{\tau^H}$ denotes the successor map in the above $G$-system;\label{four}
    \item obtaining the $\Z$-system $((X^H\times\tilde\O)_A,(\Sigma^H\otimes\Theta)_A,(\mu^H\times\nu)_A,(S^{\tau^H})_A)$ by inducing on $A$ within the previous $\Z$-system;\label{five} 
    \item finally, building the ultimate $G$-system as the result of the application of the $\sigma$-construction to the preceding $\Z$-system. We claim that it has the form $(X\times\tilde\O\times\tilde\O,\Sigma\otimes\Theta\otimes\Theta,\mu\times\nu\times\nu,(\tau^H)_A)$. \label{six}
    \end{enumerate}
    
We shall now argue that the ultimate $G$-system indeed has the declared form.
By Lemma~\ref{comp1}, the system $(X^H\times\tilde\O,\Sigma^H\otimes\Theta,\mu^H\!\times\nu,S^{\tau^H})$ appearing in step~\eqref{four} is the direct product of $\Z$-systems 
$$
(X^H,\Sigma^H,\mu^H,S^H)\times(\tilde\O,\Theta,\nu,\tilde S),
$$
which we can also write as 
$$
(X^H\times\tilde\O,\Sigma^H\otimes\Theta,\mu^H\times\nu,S^H\times\tilde S).
$$
Next, in step~\eqref{five}, we induce on $A$ in the usual way for $\Z$-actions. Using~\eqref{sts} with regard to the first coordinate and observing how the action of $\tilde S$ on the third coordinate progresses, we can see that this inducing will result in the action on $X\times\{1\}\times\tilde\O$ given by 
$$
(x,1,\prec)\mapsto(S(x),1,\tilde S^{H(x)}(\prec)),
$$
where $\tilde S^{H(x)}$ denotes the $H(x)$th iterate of $\tilde S$.
We can safely ignore the constant middle coordinate.
We have obtained a skew product with $(X,\Sigma,\mu,S)$ in the base and with the fiber-maps $\tilde S^{H(x)}$ on $(\tilde\O,\Theta,\nu)$.

The final step~\eqref{six} is the application of the $\sigma$-construction to that skew product system. The space of the resulting $G$-action $(\tau^H)_A$ is $(X\times\tilde\O\times\tilde\O,\Sigma\otimes\Theta\otimes\Theta,\mu\times\nu\times\nu)$ (as claimed) and the action is a ``double skew product'' with the last coordinate system $(\tilde\O,\Theta,\nu,\rho)$ in the base, transformations on the first coordinate depending on the last coordinate, and transformations on the second coordinate depending on both the first and last coordinates. This implies that by dropping the second coordinate, we obtain a factor $G$-action (which we now denote by $\sigma$) on $(X\times\tilde\O,\Sigma\otimes\Theta,\mu\times\nu)$. This action is exactly the same as in Lemma~\ref{comp2}: it is the action on $X\times\tilde\O$ that results by applying the $\sigma$-construction to the $\Z$-system generated by the successor map $S$. By that lemma, the graph $\Phi$ of $\phi$ is $\sigma$-invariant and the respective restriction of $\sigma$ isomorphic to $(X,\Sigma,\mu,\tau)$, as desired.  
\end{proof}

\begin{thm}\label{indtow}
Let $(X,\Sigma,\mu,\tau,\phi)$ be a multiordered $G$-system with a multiorder factor $(\tilde\O,\Theta,\nu,\rho)$. Let $A\in\Sigma$ be a set of positive measure which meets almost every orbit. 
Let $(A\times\tilde\O,\Sigma_A\otimes\Theta,\mu_A\times\nu,\tau_A)$ be the $G$-action induced on $A$ as constructed in subsection~\ref{defind}. Define $H\colon A\to\N$ as the first return time to $A$ 
under the successor map $S$ and extend it to $A\times\tilde\O$ by $H(x,\prec)=H(x)$. Notice that, by Kac's theorem, $H$ has a finite integral with respect to $\mu_A\times\nu$ (equal to $\frac{\mu(A')}{\mu(A)}$ as explained in the second paragraph of Section~\ref{tower}). Then the tower system over  
$(A\times\tilde\O,\Sigma_A\otimes\Theta,\mu_A\times\nu,\tau_A)$ with the height function $H$, built according to the construction in subsection~\ref{deftow}, has the form $(X\times\tilde\O\times\tilde\O,\Sigma\otimes\Theta\otimes\Theta,\mu\times\nu\times\nu,(\tau_A)^H)$, and the projection on the first and third coordinates is a factor map. Let $(X\times\tilde\O,\Sigma\otimes\Theta,\mu\times\nu,\sigma)$ denote the respective factor $G$-system.
Let $\Phi$ denote the graph of $\phi$ in this factor system. Then $\Phi$ is $\sigma$-invariant and the restriction of $\sigma$ to $(\Phi,\Sigma_\Phi,\mu_\Phi)$ is isomorphic to the original $G$-system $(X,\Sigma,\mu,\tau)$.
\end{thm}

\begin{proof}The proof is very similar to the preceding one.
The formulation of the lemma refers to a $G$-system whose construction involves six steps altogether: 
\begin{enumerate}
    \item Passing from the multiordered $G$-system $(X,\Sigma,\mu,\tau,\phi)$ to the $\Z$-system $(X,\Sigma,\mu,S)$ with the action of the successor map $S$;
    \item building the induced $\Z$-system $(A,\Sigma_A,\mu_A,S_A)$;  
    \item building the $G$-system
    $(A\times\tilde\O,\Sigma_A\otimes\Theta,\mu_A\!\times\nu,\tau_A)$ by applying the $\sigma$-construction to the preceding $\Z$-system;
    \item passing to the $\Z$-system $(A\times\tilde\O,\Sigma_A\otimes\Theta,\mu_A\!\times\nu,S^{\tau_A})$, where 
    $S^{\tau_A}$ denotes the successor map in the above $G$-system;\label{four1}
    \item obtaining the $\Z$-system $((A\times\tilde\O)^H,(\Sigma_A\otimes\Theta)^H,(\mu_A\times\nu)^H,(S^{\tau_A})^H)$ by applying the tower construction to the previous $\Z$-system;\label{five1} 
    \item finally, building the ultimate $G$-system as the result of the application of the $\sigma$-construction to the preceding $\Z$-system. We claim that it has the form $(X\times\tilde\O\times\tilde\O,\Sigma\otimes\Theta\otimes\Theta,\mu\times\nu\times\nu,(\tau_A)^H)$. \label{six1}
    \end{enumerate}

We shall now argue that the ultimate $G$-system indeed has the declared form.
By Lemma~\ref{comp1}, the system $(A\times\tilde\O,\Sigma_A\otimes\Theta,\mu_A\!\times\nu,S^{\tau_A})$ appearing in step~\eqref{four1} is the direct product of $\Z$-systems 
$$
(A,\Sigma_A,\mu_A,S_A)\times(\tilde\O,\Theta,\nu,\tilde S),
$$
which we can also write as 
$$
(A\times\tilde\O,\Sigma_A\otimes\Theta,\mu_A\times\nu,S_A\times\tilde S).
$$
The standard construction of the tower system for $\Z$-actions in step~\eqref{five1} will now result in the transformation defined on $A^H\times\tilde\O\subset A\times\N\times\tilde\O$ by the formula  
$$
(a,n,\prec)\mapsto
\begin{cases}
(a,n+1,\prec)&\text{if }1\le n<H(a),\\
(S_A(a),1,\tilde S(\prec))&\text{if }n=H(a).
\end{cases}
$$
The first two coordinates jointly represent the system $(A^H,(\Sigma_A)^H,(\mu_A)^H,(S_A)^H)$, which, by \eqref{tst}, is isomorphic to $(X,\Sigma,\mu,S)$. The action on the third coordinate depends on the first two and has the form  $\tilde S^{\eps(a,n)}$ where $\eps(a,n)=1$ if $n=H(a)$ and $0$ otherwise. Notice that the correspondence between $A^H$ and $X$ is such that $n=H(a)$ holds exactly when the respective $x$ belongs to $A'=S^{-1}(A)$. We have shown that the resulting tower $\Z$-system is isomorphic to the skew product with $(X,\Sigma,\mu,S)$ in the base and with the fiber-maps $\tilde S^{\mathbbm1_{\!A'}(x)}$.

From here, we continue verbatim as in the preceding proof. Note that the action $\sigma$ comes out the same as before.
\end{proof}


\end{document}